\documentclass[10pt]{amsart}

\usepackage{amssymb,amsmath,amsthm}
\usepackage{tikz}
\usepackage{tikz-cd}
\usepackage[arc,all]{xy}
\usepackage{eucal}
\usepackage{color}
\usepackage{comment}
\usepackage[colorlinks=true,linkcolor=blue,urlcolor=black,bookmarks=false,bookmarksopen=false]{hyperref}

\theoremstyle{plain}

\newcounter{ssec}[section]

\newtheorem{cor}[ssec]{Corollary}
\newtheorem{lem}[ssec]{Lemma}
\newtheorem{thm}{Theorem}
\newtheorem{prop}[ssec]{Proposition}
\newtheorem{notation}[ssec]{Notations}

\theoremstyle{definition}

\theoremstyle{remark}

\newcounter{srem}[section]

\newtheorem{rem}[srem]{Remark}

\newcommand{\Z}{\mathbb{Z}}

\newcommand{\lp}{_{(p)}}

\newcommand{\opn}{\operatorname}

\numberwithin{equation}{section}

\title[On The cohomology of $BPSp(n)$]{On The cohomology of the classifying space of projective Symplectic Groups}

\author{Zhilei Zhang and Linan Zhong}

\address{School of Science, Xi’an Shiyou University,
 Xi’an 710065, P. R. China}

\email{15829207515@163.com}


\thanks{The first draft of this work was completed in December 2024. This is a revised version.}

\begin{document}

\begin{abstract}
    Let $PSp(n)$ denote the projective symplectic group of rank $n$, and let $BPSp(n)$ be its classifying space. In this paper, we employ the Serre spectral sequence to determine the ring structure of $H^*(BPSp(n);\Z)$ in dimensions $\le 8$. 
\end{abstract}

\maketitle

\section{Introduction}
Let $G$ be a topological group and $BG$ its classifying space. The computation of the cohomology of $BG$ is a fundamental problem in algebraic and geometric topology, with its results playing a pivotal role in the classification of fiber bundles. By Brown's representability theorem, the equivalence classes of principal $G$-bundles over a CW complex $X$ correspond bijectively to the homotopy classes of maps $[X,BG]$. The induced cohomology homomorphism $f^*:H^*(BG)\to H^*(X)$ from a map $f:X\to BG$ serves as a critical tool for investigating the topological properties of principal $G$-bundles, wherein the cohomological information of the classifying space $BG$ holds central theoretical significance.

Furthermore, the cohomology of classifying spaces exhibits substantial application value across multiple cutting-edge research fields. For instance, the cohomology of $BU_n$ and $BPSp(n)$ has been utilized in \cite{cordova2020anomalies} and \cite{garcia2019dai} to study anomaly phenomena in particle physics. The cohomology of $BPU_n$ plays a key role in addressing the topological period-index problem, as demonstrated in \cite{antieau2014period}, \cite{antieau2014topological}, \cite{gu2019topological}, and \cite{gu2020topological}. When $G$ is a quotient group of $SL_n$ modulo a central subgroup, the cohomology of $BG$ was employed in \cite{Ben-2016} to construct a counterexample to the integral Tate conjecture. For certain specific topological groups, the cohomology of their classifying spaces has been used in \cite{KK-2003} to analyze associated bundles. Most recently, in \cite{fan2025}, Fan leveraged the cohomology of $BPU_n$ to refute a conjecture proposed by Adams. Additionally, abundant results exist concerning the cohomology of $BG$ for other groups $G$, such as \cite{HN_2018} and \cite{San-1999}.

This paper focuses on the case where $G=PSp(n)$, the $n$-th projective symplectic group. Specifically, $PSp(n)$ is the quotient group of the $n$-th symplectic group $Sp(n)$ (the group of $n\times n$ symplectic matrices) by its center $\{\pm I_n\}\cong\Z/2$, where $I_n$ denotes the $n\times n$ identity matrix. 

To date, all known results regarding the cohomology of $BPSp(n)$ have primarily concentrated on cohomology with coefficients $\Z/2$. For $n=1$, $PSp(1)\cong SO_3$ and the integral cohomology of $BSO_3$ is known (see \cite{Brown82}). For $n=2k+1$ or $n=4k+2$, Kono and Mimura computed the $\Z/2$-coefficient cohomology using the Eilenberg-Moore spectral sequence in \cite{Kono-Mimura75Psp}. In \cite{Toda86}, Toda calculated $H^*(BPSp(4);\Z/2)$ and reaffirmed Kono-Mimura's results for $H^*(BPSp(4k+2);\Z/2)$. Notably, none of these works have addressed the integral cohomology $H^*(BPSp(n);\Z)$ for $n\ge 2$.

\begin{notation}
Let $H^* (-)$ denote the integral cohomology $H^*(-;\Z)$. For an abelian group $A$ and a prime number $p$, let $A\lp$ denote the localization of $A$ at $p$, and let $_pA$ denote the $p$-primary subgroup of $A$, i.e. the subgroup consisting of torsion elements whose order is a power of $p$.
\end{notation}

We now outline our approach to studying $H^*(BPSp(n))$ for arbitrary $n$. For a prime $p\not=2$, the space $B(\Z/2)$ $p$-locally contractible. Consequently, the Serre spectral sequence associated to the fiber sequence $B(\Z/2)\to BSp(n)\to BPSp(n)$ yields
\begin{equation}
    \label{equ:p subgroup p is not 2}
    H^*(BPSp(n))_{(p)}\cong H^*(BSp(n))_{(p)}=\Z_{(p)}[q_1, q_2, \dots, q_n ], 
\ p\not= 2.
\end{equation}
In other words, $_pH^*(BPSp(n))=0$. Similarly, since $H^*(B(\Z/2);\mathbb{Q})=0$, we also have
\begin{equation}
\label{equ:torsion-free}
    H^*(BPSp(n);\mathbb{Q})\cong
    H^*(BSp(n);\mathbb{Q})=
    \mathbb{Q} [q_1, q_2, \dots, q_n].
\end{equation}

\begin{prop}
\label{pro:n-torsion}
If $x\in H^*(BPSp(n))$ is a torsion class, then there exists some $i\geq 0$ such that $2^ix = 0$.
\end{prop}
In this paper, we use the Serre spectral sequence to determine the ring structure of $H^*(BPSp(n);\Z)$ in dimensions $\le 8$. Our main result is as follows.

\begin{thm}\label{thm: main thm}
For an integer $n\ge 2$, $H^*(BPSp(n);\Z)$ in dimensions $\le 8$ is isomorphic to the graded ring:
\[ \Z[e_1, e_2, x_3, x_5, x_7]/(2x_3, \gcd(n,4)x_5, \gcd(n,2)x_7). \]
Here, the degree of $e_i$ is $4i$ and the degree of $x_i$ is $i$. 
\end{thm}

\begin{rem}
\label{rem:cohomology of BPSp(1)}
    The case $n=1$ differs: there is no generator $e_2$. In fact, $PSp(1)\simeq SO_3$. By \cite{Brown82}, $H^*(BPSp(1);\Z)\cong H^*(BSO_3;\Z)\cong\Z[e]\otimes_{\Z}\Z/2\{x\}$, where the degrees of $e,x$ are $4$ and $3$ respectively. 
\end{rem}

\subsection*{Organization of the paper}
In Section \ref{sec:spectral_sequence}, we introduce the Serre spectral sequence used to compute the cohomology of $BPSp(n)$. In Section \ref{sec: The cohomology of BPSp(n) in dimensions<=8}, we explicitly compute $H^*(BPSp(n);\Z)$ in dimensions $\le 8$ using this spectral sequence.

\section{The spectral sequences}\label{sec:spectral_sequence}
We will compute the cohomology of $BPSp(n)$ using the Serre spectral sequence ${^U}\!E$ described in \eqref{eq: E2 of U convergence}. This section establishes the basic framework for ${^U}\!E$.

\subsection{The Serre spectral sequence $^U\! E$}

Consider the short exact sequence of Lie groups
$$1 \to \Z/2 \to Sp(n) \to PSp(n) \to 1,$$
which induces a fiber sequence of their classifying spaces
$$B(\Z/2) \to BSp(n) \to BPSp(n).$$
Since $B(\Z/2)$ has the homotopy type of the Eilenberg-Mac Lane space $K(\Z/2, 1)$, this gives rise to the associated fiber sequence
\begin{equation}\label{eq: fiber sequence U}
U: ~ BSp(n) \xrightarrow{P} BPSp(n) \xrightarrow{\chi} K(\Z/2, 2).
\end{equation}

We compute $H^*(BPSp(n))$ via the Serre spectral sequence associated to \eqref{eq: fiber sequence U}, denoted ${^U}\!E$. The $E_2$-page of ${^U}\!E$ is given by
\begin{equation}\label{eq: E2 of U convergence}
^U\! E^{s, t}_{2} = H^{s}(K(\Z/2,2);H^{t}(BSp(n))) \Longrightarrow H^{s+t}(BPSp(n)),
\end{equation}
with higher differentials of the form $d_r: {^U\!E}_r^{s,t}\to {^U\!E}_r^{s+r,t-r+1}$.

To carry out explicit computations, we require the cohomology of $K(\Z/2,2)$ and $BSp(n)$. We first summarize the low-dimensional integral cohomology of $K(\Z/2,2)$:
\begin{prop}[\cite{gu2019topological}]\label{prop: cohomology of K Zmod2 2 below 9}
The integral cohomology of $K(\Z/2,2)$ in dimensions $\le 8$ is isomorphic to the graded commutative ring:
\[ \Z[x_3, x_5, x_7]/(2x_3,4x_5,2x_7), \]
where the degree of $x_i$ is $i$.
\end{prop}

\begin{rem}
For notational convenience, we occasionally abuse notation by letting these generators denote their images in $H^*(BPSp(n))$ under the homomorphism induced by the map $\chi: BPSp(n)\to K(\Z/2,2)$ in the fiber sequence $U$.
\end{rem}

Recall that the cohomology of $BSp(n)$ is 
\begin{equation}\label{equation: cohomology of BSp(n)}
    H^*(BSp(n)) = \Z[q_1,q_2,\dots,q_n],\ |q_i|=4i,
\end{equation}
which is torsion-free. The $E_2$-page in \eqref{eq: E2 of U convergence} thus takes the tensor product form:
\begin{equation}\label{equation: tensor form E2 of U}
    ^U\! E^{s, t}_2 \cong H^s(K(\Z/2,2)) \otimes H^t(BSp(n)).
\end{equation}

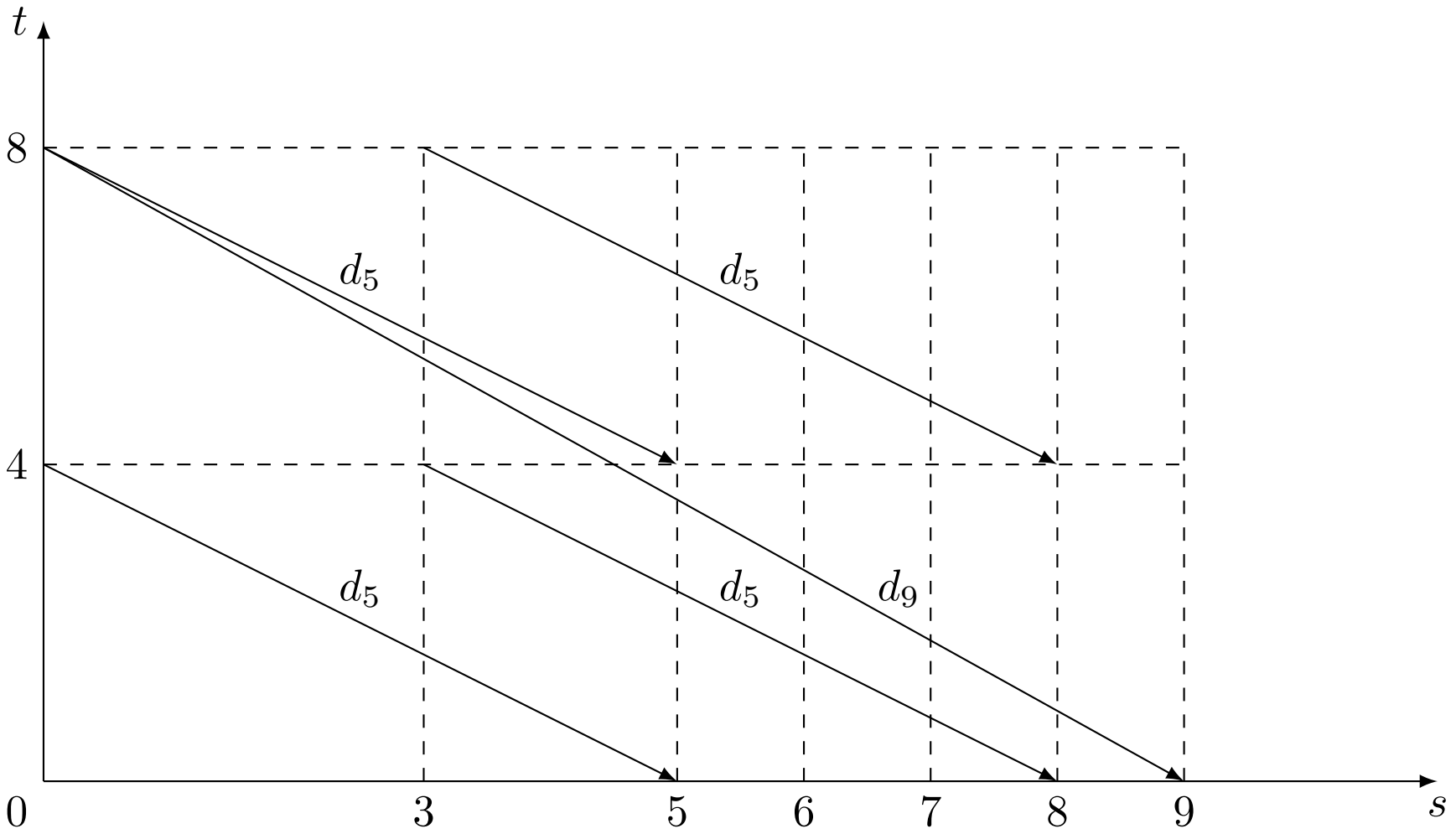
\begin{figure}
    \centering
    \begin{tikzpicture}
    \draw[-latex] (0,0) node [below left] {$0$} --(11,0) node [below] {$s$};
    \draw[-latex] (0,0)  --(0,6) node [left] {$t$};
    \draw[dashed](0,2.5) node [left] {$4$}--(9,2.5) ;
     \draw[dashed](0,5) node [left] {$8$}--(9,5) ;
     \draw[dashed](3,0) node [below] {$3$}--(3,5) ;
     \draw[dashed](5,0) node [below] {$5$}--(5,5) ;
     \draw[dashed](6,0) node [below] {$6$}--(6,5) ;
     \draw[dashed](7,0) node [below] {$7$}--(7,5) ;
     \draw[dashed](8,0) node [below] {$8$}--(8,5) ;
     \draw[dashed](9,0) node [below] {$9$}--(9,5) ;
     \draw[-latex] (0,5)--(2.5,3.75) node
     [above]{$d_5$}--(5,2.5);
     \draw[-latex] (0,2.5)--(2.5,1.25) node
     [above]{$d_5$}--(5,0) ;
     \draw[-latex] (3,5)--(5.5,3.75) node
     [above]{$d_5$}--(8,2.5);
     \draw[-latex] (3,2.5)--(5.5,1.25) node
     [above]{$d_5$}--(8,0) ;
     \draw[-latex] (0,5)--(6.75,1.25) node
     [above]{$d_9$}--(9,0);
    \end{tikzpicture}
    \caption{The $E_2$ page of the spectral sequence ${^U\!E}$}
    \label{fig:differentials in U S.S.}
\end{figure}

By Proposition \ref{prop: cohomology of K Zmod2 2 below 9}, the nonvanishing terms of $^U\! E^{s, t}_2$ and the nontrivial differentials in the range $s+t\le 8$ are illustrated in Figure \ref{fig:differentials in U S.S.}.

\subsection{The auxiliary spectral sequence $^T\! E$ and $^K\! E$}

The differentials in $^U\!E$ is difficult to compute directly. So we adopt a strategy analogous to that in \cite{gu2019cohomology,gu_zzz}, which involves comparing $^U\!E$ with two auxiliary spectral sequences.

Let $T^n$ be the maximal torus of $Sp(n)$ and $\psi: T^n\to Sp(n)$ the inclusion map. Quotienting by $\{\pm I_n\}\cong\Z/2$ yields another inclusion of maximal tori
\[\psi': PT^n\to PSp(n),\]
along with the short exact sequence of Lie groups
\[1\to \Z/2\to T^n\to PT^n\to 1,\]
where $T^n\to PT^n$ is the quotient map. This induces the fiber sequence of classifying spaces
\begin{equation}\label{eq: fiber sequence T}
T: ~ BT^n \to BPT^n \to K(\Z/2,2).
\end{equation}

Similarly, the short exact sequence of Lie groups
\[1\to \Z/2\to S^1\to PS^1\to 1,\]
gives rise to the fiber sequence
\begin{equation}\label{eq: fiber sequence K}
K: ~ BS^1 \to BPS^1 \to K(\Z/2,2).
\end{equation}

Identify the inclusion $\varphi: S^1\to T^n$ as the diagonal map. These fiber sequences fit into the following homotopy commutative diagram:
\begin{equation}\label{eq:3_by_3_diag}
    \begin{tikzcd}
       K\arrow[d,"\Phi"]:& BS^1\arrow[r]\arrow[d,"B\varphi"]& BPS^1\arrow[r]\arrow[d]&
        K(\Z/2,2)\arrow[d,"="]\\
        T:\arrow[d,"\Psi"]& BT^n\arrow[r]\arrow[d,"B\psi"]& BPT^n\arrow[r]\arrow[d,"B\psi'"]& K(\Z/2,2)\arrow[d,"="]\\
        U:& BSp(n)\arrow[r]& BPSp(n)\arrow[r]& K(\Z/2,2)
    \end{tikzcd}
\end{equation}
Here, the map $B\varphi: BS^1\to BT^n$ induces the ring homomorphism
\[B\varphi^*\colon H^*(BT^n) = \Z[v_1,\cdots,v_n] \to H^*(BS^1) = \Z[v],\ v_i\mapsto v.\]
The map $B\psi: BT^n\to BSp(n)$ induces an injective ring homomorphism (\cite{Borel1953}, \cite{Toda86})
\begin{equation}\label{equation: cohomology map BSpn to BTn}
    \begin{split}
        B\psi^*: H^*(BSp(n)) = \Z[q_1,\cdots,q_n] &\to H^*(BT^n) = \Z[v_1,\cdots,v_n],\\
        q_i &\mapsto \sigma_i(v_1^2,\cdots,v_n^2),
    \end{split}
\end{equation}
where $\sigma_i(v_1^2,\cdots,v_n^2)$ denotes the $i$-th elementary symmetric polynomial in the variables $v_1^2,\cdots,v_n^2$.

Denote the Serre spectral sequences associated to $U$, $T$, and $K$ by $^U\! E$, $^T\! E$, and $^K\! E$ respectively, with corresponding differentials ${^U\!d}_*^{*,*}$, ${^T\!d}_*^{*,*}$, and ${^K\!d}_*^{*,*}$.

\begin{prop}
    \label{prop: differentials in K E}
    In the spectral sequence $^K\!E$, we have
    \[ {^K\!d}_3^{0,2}(v)=x_3,\ {^K\!d}_5^{0,4}(v^2)=x_5,\ {^K\!d}_7^{0,6}(4v^3)=x_7. \]
\end{prop}
\begin{proof}
    First, note that $PS^1 = S^1/(\Z/2) \cong S^1$, so $H^*(BPS^1)$ is torsion-free. This implies that for the spectral sequence $^K\!E$, the term $^K\!E_{\infty}^{s,0}$ (whose torsion contributes to the torsion part of $H^*(BPS^1)$) must also be torsion-free for all $s\ge 0$.
    
    By Proposition \ref{prop: cohomology of K Zmod2 2 below 9}, the low-dimensional integral cohomology of $K(\Z/2,2)$ is given by:
    \begin{equation*}
        \begin{split}
            ^K\!E_2^{3,0}= & H^3(K(\Z/2,2))=\Z/2\{x_3\},\\
            ^K\!E_2^{5,0}= & H^5(K(\Z/2,2))=\Z/4\{x_5\},\\
            ^K\!E_2^{7,0}= & H^7(K(\Z/2,2))=\Z/2\{x_7\}.
        \end{split}
    \end{equation*}

    Since $^K\!E_{\infty}^{s,0}$ is torsion-free, these torsion classes in $^K\!E_2^{s,0}$ cannot survive to the $E_\infty$-page, i.e. they must be the images of higher differentials. We analyze each case separately:
    
    (1) For $^K\!E_2^{3,0} = \Z/2\{x_3\}$: A degree argument shows that $^K\!E_*^{3,0}$ cannot support nontrivial differentials and can only be the image of $^K\!d_3^{0,2}$. Since $^K\!E_2^{0,2} = H^2(BS^1) = \Z\{v\}$, we have $^K\!d_3^{0,2}(v) = x_3$. Additionally, $2v \in {^K\!E}_2^{0,2}$ is a permanent cocycle.
    
    (2) For $^K\!E_2^{5,0} = \Z/4\{x_5\}$: By analogous degree reasoning, $^K\!E_*^{5,0}$ can only be the image of $^K\!d_5^{0,4}$. Since $^K\!E_2^{0,4} = H^4(BS^1) = \Z\{v^2\}$, we conclude $^K\!d_5^{0,4}(v^2) = x_5$.
    
    (3) For $^K\!E_2^{7,0} = \Z/2\{x_7\}$: This term can only be the image of $^K\!d_7^{0,6}$. Recall $^K\!E_2^{0,6} = H^6(BS^1) = \Z\{v^3\}$. By the Leibniz rule, 
    \[^K\!d_3^{0,6}(v^3) = 3v^2 \cdot {^K\!d}_3^{0,2}(v) = 3v^2x_3 \neq 0.\]
    So $^K\!E_4^{0,6} = \opn{Ker}\, ^K\!d_3^{0,6} = \Z\{2v^3\}$. Since $2v$ is a permanent cocycle, 
    \[^K\!d_5^{0,6}(2v^3) = 2v \cdot {^K\!d}_5^{0,4}(v^2) = 2vx_5 \neq 0,\]
    which is 2-torsion in $^K\!E_5^{5,2} = \Z/4\{vx_5\}$. Thus, $^K\!E_7^{0,6} = \opn{Ker}\, ^K\!d_5^{0,6} = \Z\{4v^3\}$, and we have $^K\!d_7^{0,6}(4v^3) = x_7$.
\end{proof}
By the functoriality of the Serre spectral sequence, we obtain the following relation between the differentials of $^T\!E$ and $^K\!E$.
\begin{prop}
    \label{prop: T d and K d}
    The differential $^{T}\!d_r^{*,*}$ satisfies
    \[ ^T\!d_r^{*,2t}(v_i^t\xi)=(B\pi_i)^*(^K\!d_r^{*,2t}(v^t\xi)),\]
    where $\xi\in {^T\!E}_r^{*,0}$ and $\pi_i:T^n\to S^1$ is the projection of $i$th diagonal entry.
\end{prop}
Combining Proposition \ref{prop: differentials in K E} and Proposition \ref{prop: T d and K d}, we immediately derive the key differentials for $^T\!E$.
\begin{cor}
    \label{cor: higher differential in T}
    In the spectral sequence $^T\!E$, for all $1\le i\le n$, we have
    \begin{enumerate}
        \item ${^T\!d}_3^{0,2}(v_i)=x_3$.
        \item ${^T\!d}_5^{0,4}(v_i^2)=x_5$.
    \end{enumerate}
\end{cor}
Combining the Leibniz rule and Corollary \ref{cor: higher differential in T}, we establish the following key formula for the differential $^T\!d_5$.
\begin{prop}
    \label{prop: formal divergence}
    For each $1\le i\le n$, let $t_i=v_i^2$. Given any polynomial $\theta(t_1,\cdots,t_n)\in {^T\!E}_r^{0,t}$, the differential $^{T}\!d_5^{0,t}$ satisfies
    \[^{T}\!d_5^{0,t}(\theta(t_1,\cdots,t_n))=\sum_{i=1}^n \frac{\partial}{\partial t_i} \theta(t_1,\cdots,t_n)\cdot x_5.\]
\end{prop}
This polynomial differential formula immediately implies a general result for the differentials $^U\!d_5$ of the Pontryagin classes $q_k$.
\begin{cor}
    \label{cor: d5 qi}
    Let $q_0 = 1$. For all $1\le k\le n$, the differential $^U\!d_5$ in the spectral sequence $^U\!E$ satisfies ${^U\!d}_5^{0,4k}(q_k)=(n-k+1)q_{k-1}x_5$.
\end{cor}
\begin{proof}
    Recall the morphism of spectral sequences $\Psi^*: {^U\!E} \to {^T\!E}$ induced by the fiber sequence morphism $\Psi$ (see \eqref{eq:3_by_3_diag}). By definition, $\Psi^*(q_k) = \sigma_k(t_1,\cdots,t_n)$, where $\sigma_k$ denotes the $k$-th elementary symmetric polynomial in the variables $t_1,\cdots,$ $t_n$. Applying Proposition \ref{prop: formal divergence} to $\theta = \sigma_k$, we have
    \begin{equation*}
        \begin{split}
            \Psi^*({^U\!d}_5^{0,4k}(q_k))= & \ {^T\!d}_5^{0,4k}(\Psi^*(q_k))={^T\!d}_5^{0,4k}(\sigma_k(t_1,\cdots,t_n))\\
            = &\ (n-k+1)\sigma_{k-1}(t_1,\cdots,t_n)x_5\\
            = &\ \Psi^*((n-k+1)q_{k-1}x_5).
        \end{split}
    \end{equation*}
    
    To conclude, note that $\Psi^*: {^U\!E}_2^{*,*} \to {^T\!E}_2^{*,*}$ is injective. Moreover, a degree inspection (refer to Figure \ref{fig:differentials in U S.S.}) confirms that ${^U\!E}_5^{s,t} = {^U\!E}_2^{s,t}$ for all bidegrees $(s,t)$. Hence, ${^U\!d}_5^{0,4k}(q_k) = (n - k + 1)q_{k-1}x_5$.
\end{proof}
Using Corollary \ref{cor: d5 qi} and the Leibniz rule, we can explicitly compute the following differentials in $^U\!E$. 
\begin{prop}
    \label{prop: d5 qi}
    In the spectral sequence $^U\!E$, we have
    \[{^U\!d}_5^{0,4}(q_1)=nx_5,\ {^U\!d}_5^{0,8}(q_2)=(n-1)q_1x_5, \ {^U\!d}_5^{0,8}(q_1^2)=2nq_1x_5,\ {^U\!d}_5^{3,4}(q_1x_3)=nx_5x_3.\]
\end{prop}

\section{The cohomology of $BPSp(n)$ in dimensions $\le 8$}
\label{sec: The cohomology of BPSp(n) in dimensions<=8}

In this section, we explicitly compute the integral cohomology of $BPSp(n)$ in dimensions $\le 8$ using the spectral sequence ${^U\!E}$. For the range $s+t\le 8$, all nontrivial differentials in ${^U\!E}$-except for ${^U\!d}_9^{0,8}$-have already been determined in Proposition \ref{prop: d5 qi} (see Figure \ref{fig:differentials in U S.S.} for a visual summary of these differentials). Then we characterize the $E_\infty$-page of ${^U\!E}$ as follows.

\begin{lem}
    \label{lem:E inf when s+t<=8}
    In the spectral sequence $^U\!E$, the following hold for the $E_\infty$-page:
    \begin{enumerate}
        \item ${^U\!E}_{\infty}^{3,0}={^U\!E}_{\infty}^{6,0}={^U\!E}_{\infty}^{7,0}=\Z/2$, generated by $x_3, x_3^2$, and $x_7$ respectively. 
        \item ${^U\!E}_{\infty}^{5,0}=\Z/\gcd(n,4)\{ x_5\}$,  ${^U\!E}_{\infty}^{8,0}=\Z/\gcd(n,2)\{x_3x_5\}$.
        \item ${^U\!E}_{\infty}^{3,4}=\Z/\gcd(n,2)\{\frac{2}{\gcd(n,2)}q_1x_3\},\ {^U\!E}_{\infty}^{0,4}=\Z\{\frac{4}{\gcd (n,4)}q_1\}$ and
        \begin{equation*}
            \begin{split}
            {^U\!E}_9^{0,8}=
                \begin{cases}
                    \Z\{\frac{4}{\gcd (n-1,4)}q_2 \}\oplus\Z\{\frac{2}{\gcd (n,2)}q_1^2\}, & \text{ if } \gcd(n-1,4)\not=2.\\
                    \Z\{q_2+q_1^2 \}\oplus\Z\{2q_1^2\}, & \text{ if } \gcd(n-1,4)=2.\\
                \end{cases}
            \end{split}
        \end{equation*}
        \item ${^U\!E}_{\infty}^{s,t}=0$ for other $s,t$ with $0<s+t\le 8$.
    \end{enumerate}
\end{lem}
\begin{proof}
    For $s+t\le 8$, a degree inspection confirms that the only nontrivial differentials are those computed in Proposition \ref{prop: d5 qi} and ${^U\!d}_9^{0,8}$ (see Figure \ref{fig:differentials in U S.S.}). We verify each claim individually:
    
    (1) ${^U\!E}_{\infty}^{3,0}={^U\!E}_2^{3,0}=\Z/2\{x_3\}$. Similarly for ${^U\!E}_{\infty}^{6,0}$ and ${^U\!E}_{\infty}^{7,0}$.

    (2) ${^U\!E}_{\infty}^{5,0}={^U\!E}_6^{5,0}={^U\!E}_5^{5,0}/\opn{Im}\, {^U\!d}_5^{0,4}$, with ${^U\!d}_5^{0,4}: {^U\!E}_5^{0,4}\to {^U\!E}_5^{5,0}$. Recall that
    \[{^U\!E}_5^{0,4}={^U\!E}_2^{0,4}=\Z\{q_1\},\ {^U\!E}_5^{5,0}={^U\!E}_2^{5,0}=\Z/4\{x_5\}.\]
    By Proposition \ref{prop: d5 qi}, $\opn{Im}\, {^U\!d}_5^{0,4}$ is generated by $nx_5$ and thus ${^U\!E}_{\infty}^{5,0}=\Z/\gcd(n,4)\{ x_5\}$. Similarly for ${^U\!E}_{\infty}^{8,0}$.

    (3) ${^U\!E}_{\infty}^{3,4}={^U\!E}_6^{3,4}=\opn{Ker}\, {^U\!d}_5^{3,4}$, with ${^U\!d}_5^{3,4}: {^U\!E}_5^{3,4}\to {^U\!E}_5^{8,0}$. Recall that 
    \[{^U\!E}_5^{3,4}={^U\!E}_2^{3,4}=\Z/2\{q_1x_3\},\ {^U\!E}_5^{8,0}={^U\!E}_2^{8,0}=\Z/2\{x_3x_5\}.\]
    By Proposition \ref{prop: d5 qi}, $\opn{Ker}\, {^U\!d}_5^{3,4}$ is generated by $\frac{2}{\gcd(n,2)}q_1x_3$ and thus 
    \[{^U\!E}_{\infty}^{3,4}=\Z/\gcd(n,2)\{\frac{2}{\gcd(n,2)}q_1x_3\}.\] Similarly for ${^U\!E}_{\infty}^{0,4}={^U\!E}_6^{0,4}=\opn{Ker}\, {^U\!d}_5^{0,4}$ and ${^U\!E}_9^{0,8}={^U\!E}_6^{0,8}=\opn{Ker}\, {^U\!d}_5^{0,8}$.
    
    (4) For other $s,t$ with $0<s+t\le 8$, ${^U\!E}_{\infty}^{s,t}={^U\!E}_2^{s,t}=0$. 
\end{proof}
To fully determine ${^U\!E}_{\infty}^{0,8}$, we need to analyze the higher differential ${^U\!d}_9^{0,8}: {^U\!E}_9^{0,8} \to {^U\!E}_9^{9,0} = H^9(K(\Z/2,2);\Z)$. We first characterize $H^9(K(\Z/2,2);\Z)$ using properties of $H^*(BPSp(1);\Z)$. The origin computation can also be referred to \cite{cartan1958}. 
\begin{lem}
    \label{lem: H9 K(Zmod2,2)}
    $H^9(K(\Z/2,2);\Z)\cong\Z/2\{x_3^3\}\oplus\Z/8\{x_9\}$, where $x_3$ is the generator of $H^3(K(\Z/2,2);\Z)\cong\Z/2$ and $x_9$ is another generator of order $8$. Moreover, in the spectral sequence $^U\!E$ for $BPSp(1)$, ${^U\!d}_9^{0,8}(2q_1^2)=x_9$.
\end{lem}
\begin{proof}
    In the spectral sequence $^U\!E$ for $BPSp(1)$, a degree argument shows that $^U\!E_*^{9,0}$ cannot support any nontrivial differential and can only be the image of $^U\!d_9^{0,8}$. By Lemma \ref{lem:E inf when s+t<=8}, $2q_1^2\not=0\in {^U\!E}_9^{0,8}$. Now we denote $x_9={^U\!d}_9^{0,8}(2q_1^2)\in {^U\!E}_9^{9,0}$.

    By Remark \ref{rem:cohomology of BPSp(1)}, $H^8(BPSp(1))\cong\Z$ is generated by $e^2$, where $e$ is the generator of $H^4(BPSp(1))\cong\Z$. By Lemma \ref{lem:E inf when s+t<=8}, in the spectral sequence $^U\!E$, $e$ is detected by the element $4q_1$, thus $e^2$ can be detected by $16q_1^2$. So ${^U\!E}_{\infty}^{0,8}={^U\!E}_{10}^{0,8}=\Z\{16q_1^2\}$. Therefore, $x_9$ is a $8$-torsion.

    Additionally, $H^9(BPSp(1))\cong\Z/2$ is generated by $x^3$, where $x$ is  the generator of $H^3(BPSp(1))\cong\Z/2$. Consider the map $\chi: BPSp(1)\to K(\Z/2,2)$ in the fiber sequence $U$. 
    
    Since $\chi^*(x_3^3)=(\chi^*(x_3))^3=x^3\not=0$, $x_3^3\not=0\in H^9(K(\Z/2,2))$. Moreover, $x_3^3\not=4x_9$ since $4x_9={^U\!d}_9^{0,8}(8q_1^2)$ implies $\chi^*(4x_9)=0\in H^9(BPSp(1))$.

    Recall that $H^*(K(\Z/2,2);\mathbb{Q})=0$. So we can write 
    \[{^U\!E}_9^{9,0}={^U\!E}_2^{9,0}=H^9(K(\Z/2,2);\Z)\cong\Z/2\{x_3^3\}\oplus\Z/2^{3+m}\{z\}\oplus T,\]
    where $T$ is a torsion group and the generator $z$ satisfies $2^mz=x_9$ with $m\ge 0$. By the definition of $x_9$, ${^U\!E}_{\infty}^{9,0}={^U\!E}_{10}^{9,0}\cong\Z/2\{x_3^3\}\oplus\Z/2^m\oplus T$. Since $H^9(BPSp(1))\cong\Z/2$, $m=0$ and $T=0$. 
\end{proof}
Using the diagonal inclusion $\Delta: BSp(1) \to BSp(n)$, we compute ${^U\!d}_9^{0,8}$ for general $n$.
\begin{lem}
    \label{lem: d9(q1^2)}
    In the spectral sequence $^U\!E$, ${^U\!d}_9^{0,8}(\frac{2}{\gcd(n,2)}q_1^2)=\frac{n^2}{\gcd(n,2)}x_9$.
\end{lem}
\begin{proof}
    Consider the map $\Delta: BSp(1) \to BSp(n)$ induced by the inclusion $Sp(1) \hookrightarrow Sp(n)$:
    \begin{equation*}
    A\to 
    \begin{pmatrix}
         A & \cdots & 0 & 0\\
         0 & A & \cdots & \vdots\\
         \vdots & \cdots & \ddots & 0\\
         0 & \cdots & \cdots & A\\
    \end{pmatrix}.
    \end{equation*}
    This inclusion also yields the maps $PSp(1) \hookrightarrow PSp(n)$ and $\Delta': BPSp(1) \to BPSp(n)$. Then we can induce the following commutative diagram:
    \[\xymatrix{& BSp(1) \ar@{->}[d]^{\Delta} \ar@{->}[r] & BPSp(1)\ar@{->}[r] \ar@{->}[d]^{\Delta'} & K(\Z/2,2) \ar@{->}[d]^{=}\\& BSp(n) \ar@{->}[r] & BPSp(n) \ar@{->}[r]  & K(\Z/2,2)\\}\]
    This diagram induces a homomorphism of Serre spectral sequence whose restriction on the bottom row of the $E_2$ pages is the identity.

    Note that the $Sp(n)$-bundle over $BSp(1)$ induced by the diagonal map $Sp(1) \to Sp(n)$ is the Whitney sum of $n$ copies of the universal $Sp(1)$-bundle, of which the total Pontryagin class is
    \[(1+q_1)^n=1+nq_1+\text{ (terms of higher degrees).}\]
    Therefore, $\Delta^*(q_1)=nq_1$. Then, 
    \[{^U\!d}_9^{0,8}(\frac{2}{\gcd(n,2)}q_1^2)={^U\!d}_9^{0,8}(\frac{2}{\gcd(n,2)}\Delta^*(q_1^2))={^U\!d}_9^{0,8}(\frac{2n^2}{\gcd(n,2)}q_1^2),\] 
    where the first differential is in the spectral sequence for $BPSp(n)$ and the last two are for $BPSp(1)$. By Lemma \ref{lem: H9 K(Zmod2,2)}, ${^U\!d}_9^{0,8}(\frac{2}{\gcd(n,2)}q_1^2)=\frac{n^2}{\gcd(n,2)}x_9$.
\end{proof}
With ${^U\!d}_9^{0,8}$ characterized, we determine ${^U\!E}_{\infty}^{0,8}$.
\begin{prop}
    \label{prop: E inf 0,8}
    In the spectral sequence $^U\!E$, 
    \[{^U\!E}_{\infty}^{0,8}=\Z\{aq_2+bq_1^2 \}\oplus\Z\{\frac{16}{\gcd (n,4)^2}q_1^2\}, \text{ for some } a,b\in\Z \text{ with } a\not=0.\]
\end{prop}
\begin{proof}
    A degree argument shows that ${^U\!E}_{\infty}^{0,8}={^U\!E}_{10}^{0,8}=\opn{Ker}\, {^U\!d}_9^{0,8}\subset {^U\!E}_9^{0,8}$. By Lemma \ref{lem:E inf when s+t<=8} and Lemma \ref{lem: d9(q1^2)}, 
    \[{^U\!d}_9^{0,8}(\frac{16}{\gcd(n,2)\gcd(\frac{n^2}{\gcd(n,2)},8)}q_1^2)=\frac{8n^2}{\gcd(n,2)\gcd(\frac{n^2}{\gcd(n,2)},8)}x_9.\]

    In particular, when $n$ is odd, ${^U\!d}_9^{0,8}(16q_1^2)=8x_9$. 
    When $n\equiv 0\mod 4$, ${^U\!d}_9^{0,8}(q_1^2)=\frac{n^2}{2}x_9$. 
    When $n\equiv 2\mod 4$, ${^U\!d}_9^{0,8}(4q_1^2)=2n^2x_9$. 

    Therefore we obtain ${^U\!E}_{\infty}^{0,8}$ from the fact that $x_9$ is a $8$-torsion.
\end{proof}
We now translate the $E_\infty$-page results into the integral cohomology of $BPSp(n)$ for dimensions $\le 8$ (excluding dimension $7$, which requires separate analysis).
\begin{prop}
    \label{prop: cohomology not=7}
    For dimensions $\le 8$ and $\not=7$, the integral cohomology of $BPSp(n)$ satisfies:
    \begin{enumerate}
        \item $H^1(BPSp(n))=H^2(BPSp(n))=0$. $H^3(BPSp(n))\cong\Z/2$, generated by $x_3$ of order $2$.
        \item $H^4(BPSp(n))\cong \Z$, generated by $e_1$ of infinite order, such that $P^*(e_1)=4\gcd (n,4)^{-1}q_1$. Here $P:BSp(n)\to BPSp(n)$ is the map in the fiber sequence $U$ (see \eqref{eq: fiber sequence U}).
        \item $H^5(BPSp(n))\cong \Z/\gcd(n,4)$, generated by $y_5$ of order $\gcd(n,4)$, such that $y_5=\chi^*(x_5)$. Here $\chi:BPSp(n)\to K(\Z/2,2)$ is the map in the fiber sequence $U$ (see \eqref{eq: fiber sequence U}).
        \item $H^6(BPSp(n))\cong\Z/2$, generated by $x_3^2$ of order $2$.
        \item $H^8(BPSp(n))\cong\Z\oplus\Z\oplus\Z/\gcd(n,2)$, generated by $e_2, e_1^2$ of infinite order and $x_3y_5$ of order $\gcd(n,2)$, such that $P^*(e_2)$ is the generator of ${^U\!E}_{\infty}^{0,8}$ as shown in Proposition \ref{prop: E inf 0,8}. 
    \end{enumerate}
\end{prop}
\begin{proof}
    Claims (1)-(4) follow directly from Lemma \ref{lem:E inf when s+t<=8}. A key observation is that for each of these dimensions, the $E_\infty$-page ${^U\!E}_{\infty}^{*,*}$ contains at most one nontrivial entry. Since the $E_\infty$-page converges to the associated graded module of $H^*(BPSp(n);\mathbb{Z})$, this single nontrivial entry uniquely determines the structure of the corresponding cohomology group.

    For claim (5): Since the only possible nontrivial entries in ${^U\!E}_{\infty}^{*,*}$ of total degree $8$ are ${^U\!E}_{\infty}^{0,8}$ and ${^U\!E}_{\infty}^{8,0}$, we have a short exact sequence of $\Z$-module
    \[0\to {^U\!E}_{\infty}^{8,0}\to H^8(BPSp(n))\to {^U\!E}_{\infty}^{0,8}\to 0.\]
    Since ${^U\!E}_{\infty}^{0,8}$ is a free $\Z$-module by Proposition \ref{prop: E inf 0,8}, the above short exact sequence splits and we obtain 
    \[H^8(BPSp(n))\cong {^U\!E}_{\infty}^{8,0}\oplus {^U\!E}_{\infty}^{0,8}.\]
\end{proof}
The cohomology of $BPSp(n)$ in dimension $7$ requires additional analysis due to the interaction of two nontrivial $E_\infty$-terms and potential group extensions. The following proposition resolves this complexity.
\begin{prop}
    \label{prop: cohomology in d=7}
    $H^7(BPSp(n))=\Z/2\oplus\Z/\gcd(n,2)$, generated by $x_7$ of order $2$ and $y_7$ of order $\gcd(n,2)$, such that $e_1x_3=x_7$.
\end{prop}
\begin{proof}
    We first establish the group structure  $H^7(BPSp(n))=\Z/2\oplus\Z/\gcd(n,2)$. 

    By Lemma \ref{lem:E inf when s+t<=8}, the only nontrivial $E_\infty$-terms contributing to total degree $7$ are ${^U\!E}_{\infty}^{7,0}$ and ${^U\!E}_{\infty}^{3,4}$. These induce the short exact sequence
    \[0\to {^U\!E}_{\infty}^{7,0}\to H^7(BPSp(n))\to {^U\!E}_{\infty}^{3,4}\to 0.\]
    
    We analyze cases based on the parity of $n$:

    \textbf{Case 1:} If $n$ is odd, ${^U\!E}_{\infty}^{3,4} =0$ and thus $ H^7(BPSp(n)) \cong {^U\!E}_{\infty}^{7,0} = \mathbb{Z}/2\{x_7\}.$

    \textbf{Case 2:} If $n$ is even, ${^U\!E}_{\infty}^{3,4} \cong \mathbb{Z}/2$. Then above short exact sequence implies $H^7(BPSp(n))$ is either $\mathbb{Z}/2 \oplus \mathbb{Z}/2$ or $\mathbb{Z}/4$. We rule out $\mathbb{Z}/4$ using two arguments:
    
    \textbf{Subcase 2.1:} $n \equiv 2 \mod 4$ or $n=4$
    
    Consider the short exact sequence $0\to\Z\xrightarrow{\times 2}\Z\to\Z/2\to 0$ and the induced exact sequence of cohomology
    \begin{equation*}
        \begin{split}
            \cdots \to H^6(BPSp(n);\Z) & \xrightarrow{f} H^6(BPSp(n);\Z) \to H^6(BPSp(n);\Z/2)\\
            & \to H^7(BPSp(n);\Z)\xrightarrow{g} H^7(BPSp(n);\Z)\to\cdots
        \end{split}
    \end{equation*}
    Here $f$ and $g$ are multiplication by 2. By Proposition \ref{prop: cohomology not=7}, $H^6(BPSp(n);\Z)=\Z/2$ and thus $f$ is trivial. Then we have the short exact sequence
    \[ 0\to \Z/2 \to H^6(BPSp(n);\Z/2)\to \opn{Ker}\, g\to 0.\]

    When $n\equiv 2\mod 4$ or $n=4$, by \cite[Theorem 4.8]{Kono-Mimura75Psp} and \cite[Proposition 4.7, Theorem 4.9]{Toda86}, $H^6(BPSp(n);\Z/2)=(\Z/2)^3$ and thus $\opn{Ker}\, g=(\Z/2)^2$. If $H^7(BPSp(n))=\Z/4$, then $\opn{Ker}\, g=\Z/2$ and it is a contradiction. So, 
    \[H^7(BPSp(n))=\Z/2\oplus \Z/2.\]

    \textbf{Subcase 2.2:} $n \equiv 0 \mod 4$
    
    Similarly to $\Delta': BPSp(1) \to BPSp(n)$, we construct the map $\Delta'': BPSp(4) \to BPSp(n)$ induced by the diagonal map $Sp(4)\hookrightarrow Sp(n)$. The above results show $H^7(BPSp(4)) \cong \mathbb{Z}/2 \oplus \mathbb{Z}/2$, with generators $x_7$ and $\beta$, where $\beta$ is detected by $q_1x_3$. Also recall the short exact sequence 
    \begin{equation}\label{equ: exact sequence in dimension 7}
        0\to {^U\!E}_{\infty}^{7,0}=\Z/2\{x_7\}\to H^7(BPSp(n))\to {^U\!E}_{\infty}^{3,4}=\Z/2\{q_1x_3\}\to 0.
    \end{equation}
    
    Suppose for contradiction $H^7(BPSp(n)) \cong \mathbb{Z}/4$, with generator $\alpha$ detected by $q_1x_3$. Then $2\alpha = x_7$. Applying $(\Delta'')^*$ and we obtain 
    \[(\Delta'')^*(2\alpha) = 2(\Delta'')^*(\alpha) = 0 \quad \text{but} \quad (\Delta'')^*(x_7) = x_7 \neq 0,\]
    which is a contradiction. Thus, $H^7(BPSp(n)) \cong \mathbb{Z}/2 \oplus \mathbb{Z}/2$.
    
    Finally we verify $e_1x_3 = x_7$.

    By Remark \ref{rem:cohomology of BPSp(1)}, $e_1x_3 = x_7$ holds for $H^*(BPSp(1))$. For general $n$, Recall that the map $\Delta': BPSp(1) \to BPSp(n)$ (induced by $Sp(1) \hookrightarrow Sp(n)$) satisfies $\Delta^*(q_1) = nq_1$.

    \textbf{Case 1:} $n \not\equiv 0 \mod 8$

    By Proposition \ref{prop: cohomology not=7}, $P^*(e_1) = \frac{4}{\gcd(n,4)}q_1$. Applying $(\Delta')^*$ to $e_1x_3$:
    \[(\Delta')^*(e_1x_3)=\Delta^*(\frac{4}{\gcd(n,4)}q_1)x_3=\frac{4n}{\gcd(n,4)}q_1x_3=\frac{n}{\gcd(n,4)}e_1x_3\not=0,\]
    since $\frac{n}{\gcd(n,4)}$ is odd. Then we choose the generators $x_7,y_7$ such that $e_1x_3=x_7$.

    \textbf{Case 2:} $n \equiv 0 \mod 8$

    Note that $e_1x_3$ is detected by $q_1x_3\in {^U\!E}_{\infty}^{3,4}$. By the exact sequence \eqref{equ: exact sequence in dimension 7}, $e_1x_3\not=0\in H^7(BPSp(n))$. Then we choose the generators $x_7,y_7$ such that $e_1x_3=x_7$.
\end{proof}

We summarize Proposition \ref{prop: cohomology not=7} and Proposition \ref{prop: cohomology in d=7} into Theorem \ref{thm: main thm}.

\subsection*{Acknowledgments}
The authors were supported by the National Natural Science Foundation of China (No. 12261091; 12001474; 12526631).  All authors contribute equally.

\bibliographystyle{plain}
\bibliography{ref}

@book{cartan1958,
  author    = {Henri Cartan},
  title     = {S{\'e}minaire {H}enri {C}artan: ann. 7 1954/1955; Alg{$\grave{e}$}bres d'Eilenberg-Maclane et homotopie},
  publisher = {Secretariat Mathematique},
  year      = {1958},
}

@article{Brown82,
title = {The Cohomology of {$BSO_n$} and {$BO_n$} with Integer Coefficients},
 author = {Edgar H. Brown},
 journal = {Proceedings of the American Mathematical Society},
 number = {2},
 pages = {283--288},
 publisher = {American Mathematical Society},
 volume = {85},
 year = {1982}
}

@article{Borel1953,
  title={Sur la cohomologie des espaces fibres principaux et de espaces homogenes de groupes de {L}ie compacts},
  author={Borel, Armand},
  journal={Annals of mathematics},
  volume={57},
  number={1},
  pages={115-207},
  year={1953},
}

@article{antieau2014period,
  title={The period-index problem for twisted topological {K}-theory},
  author={Antieau, Benjamin and Williams, Ben},
  journal={Geometry \& Topology},
  volume={18},
  number={2},
  pages={1115--1148},
  year={2014},
  publisher={Mathematical Sciences Publishers}
}

@article{antieau2014topological,
	title={The topological period--index problem over $6$-complexes},
	author={Antieau, Benjamin and Williams, Ben},
	journal={Journal of Topology},
	volume={7},
	number={3},
	pages={617--640},
	year={2014},
	publisher={Oxford University Press}
}

@article{Kono-Mimura75Psp,
    author = {Akira Kono and Mamoru Mimura},
    title = {Cohomology mod {$2$} of the Classifying Space of {$PSp(4n+2)$}},
    journal = {Publications of the Research Institute for Mathematical Sciences},
    volume={11},
    number={2},
    pages={535--550},
    year = {1975}
}

@article{Toda86,
    author = {Hiroshi Toda},
    title = {Cohomology of classifying spaces. In Homotopy theory and related topics ({K}yoto, 1984)},
    journal = {Advanced Studies in Pure Mathematics},
    volume={9},
    pages={75--108},
    year = {1987}
}

@article{fan2025,
      title={Counterexamples to a conjecture of Adams}, 
      author={Feifei Fan},
      year={2025},
      eprint={2501.07797},
      archivePrefix={arXiv},
      primaryClass={math.AT},
      url={https://arxiv.org/abs/2501.07797}, 
}

@article{gu2019cohomology,
  title={On the cohomology of the classifying spaces of projective unitary groups},
  author={Gu, Xing},
  journal={Journal of Topology and Analysis},
  volume={13},
  number={02},
  pages={535-573},
  year={2021},
  publisher={World Scientific}
}

@article{gu2019topological,
	title={The topological period--index problem over 8-complexes, {I}},
	author={Gu, Xing},
	journal={Journal of Topology},
	volume={12},
	number={4},
	pages={1368--1395},
	year={2019},
	publisher={Wiley Online Library}
}

@article{gu2020topological,
	title={The Topological Period-Index Problem over 8-Complexes, {II}},
	author={Gu, Xing},
	journal={Proceedings of the American Mathematical Society},
	volume={148},
	pages={4541-4545},
	year={2020}
}

@article{cordova2020anomalies,
  title={Anomalies in the space of coupling constants and their dynamical applications {II}},
  author={Cordova, Clay and Freed, Daniel and Lam, Ho Tat and Seiberg, Nathan},
  journal={SciPost Physics Proceedings},
  volume={8},
  number={1},
  year={2020},
  publisher={Stichting SciPost}
}

@article{garcia2019dai,
  title={{Dai-Freed} anomalies in particle physics},
  author={Garc{\'\i}a-Etxebarria, I{\~n}aki and Montero, Miguel},
  journal={Journal of High Energy Physics},
  volume={2019},
  number={8},
  pages={3},
  year={2019},
  publisher={Springer}
}

@article {gu_zzz,
    AUTHOR = {Gu, Xing and Zhang, Yu and Zhang, Zhilei and Zhong, Linan},
     TITLE = {The {$p$}-primary subgroups of the cohomology of {$BPU_n$} in
              dimensions less than {$2p+5$}},
   JOURNAL = {Proceedings of the American Mathematical Society},
    VOLUME = {150},
      YEAR = {2022},
    NUMBER = {9},
     PAGES = {4099--4111},
      ISSN = {0002-9939},
   MRCLASS = {55T10 (55R35 55R40)},
  MRNUMBER = {4446254},
       DOI = {10.1090/proc/16000},
       URL = {https://doi.org/10.1090/proc/16000},
}

@article {San-1999,
    AUTHOR = {Santos, Marta},
     TITLE = {Brown-{P}eterson cohomology and {M}orava {$K$}-theory of
              {${\rm DI}(4)$} and its classifying space},
   JOURNAL = {Fundamenta Mathematicae},
    VOLUME = {162},
      YEAR = {1999},
    NUMBER = {3},
     PAGES = {209--232},
      ISSN = {0016-2736,1730-6329},
   MRCLASS = {55N20 (55N45)},
  MRNUMBER = {1736361},
MRREVIEWER = {Nobuaki\ Yagita},
}

@article {KK-2003,
    AUTHOR = {Kono, Akira and Kuribayashi, Katsuhiko},
     TITLE = {Module derivations and cohomological splitting of adjoint bundles},
   JOURNAL = {Fundamenta Mathematicae},
    VOLUME = {180},
      YEAR = {2003},
    NUMBER = {3},
     PAGES = {199--221},
      ISSN = {0016-2736,1730-6329},
   MRCLASS = {55R10 (55P35 55S05 55T20 57T35)},
  MRNUMBER = {2063626},
MRREVIEWER = {Stephen\ T.\ Ahearn},
       DOI = {10.4064/fm180-3-1},
       URL = {https://doi.org/10.4064/fm180-3-1},
}

@article{HN_2018, 
author={Harada, Masana and Nakada, Masayuki},
title={The motivic cohomology of {$BSO_n$}}, 
journal={Mathematical Proceedings of the Cambridge Philosophical Society}, 
volume={164}, 
YEAR={2018},
DOI={10.1017/S0305004117000299}, 
number={3}, 
PAGES = {461--471},
}

@article{Ben-2016,
title = {On the integral {T}ate conjecture for finite fields and representation theory},
author = {Benjamin Antieau},
journal = {Algebraic Geometry},
volume={3}, 
YEAR={2016},
DOI={10.14231/AG-2016-007}, 
number={2}, 
PAGES = {138--149},
}

\end{document}